\documentclass[a4paper, 11pt]{article}
\usepackage[utf8]{inputenc}
\usepackage[T1]{fontenc}

\usepackage[
	sorting = nyt,
	backend = biber,
	hyperref = auto,
	backref = true,
	doi = false,
	url = false
]{biblatex}

\usepackage{amsthm}
\usepackage{amssymb}
\usepackage{mathtools}

\usepackage{stmaryrd}	\SetSymbolFont{stmry}{bold}{U}{stmry}{m}{n}
\usepackage{bm}
\usepackage{nccrules}
\usepackage{euscript}
\usepackage{mathrsfs}
\usepackage{upgreek}
\usepackage{tikz-cd}
\usetikzlibrary{positioning, shapes.geometric, patterns, graphs}
\usepackage{paralist}
\usepackage{microtype}

\usepackage[colorlinks]{hyperref}
\hypersetup{linkcolor=blue, citecolor=red, urlcolor=teal}

\newcommand{\Z}{\ensuremath{\mathbb{Z}}}

\newcommand{\CC}{\ensuremath{\mathbb{C}}}	
\newcommand{\A}{\ensuremath{\mathbb{A}}}

\newcommand{\Hom}{\operatorname{Hom}}

\newcommand{\rightiso}{\ensuremath{\stackrel{\sim}{\rightarrow}}}

\newcommand{\g}{\ensuremath{\mathfrak{g}}}

\newcommand{\cL}{\ensuremath{\mathcal{L}}}

\newcommand{\OO}{\ensuremath{\mathcal{O}}}

\newcommand{\gr}{\operatorname{gr}}

\newcommand{\hgt}{\operatorname{ht}}			

\newcommand{\Sym}{\operatorname{Sym}}

\newcommand{\X}{\ensuremath{\mathfrak{X}}}			
\newcommand{\Xp}{\ensuremath{\mathfrak{X}_{+}}}		
\newcommand{\XpH}{\ensuremath{\mathfrak{X}_{+,H}}}	
\newcommand{\lt}{\ensuremath{\bar\theta}}			
\newcommand{\Vlt}{\ensuremath{V_{\bar\theta}}}		
\newcommand{\Ds}{\ensuremath{\Delta_{\mathrm{s}}}}	
\newcommand{\Dl}{\ensuremath{\Delta_{\mathrm{l}}}}	
\newcommand{\W}{\ensuremath{\mathrm{W}}}
\newcommand{\Wl}{\ensuremath{\mathrm{W}_{\mathrm{l}}}}	
\newcommand{\Ws}{\ensuremath{\mathrm{W}^{(\mathrm{s})}}}	
\newcommand{\es}{\ensuremath{e(\mathrm{s})}}			
\newcommand{\hs}{\ensuremath{h_{\mathrm{s}}}}			
\newcommand{\mq}{\ensuremath{\overline{\mathfrak{m}}}}			
\newcommand{\rbar}{\ensuremath{\overline{r}}}			

\theoremstyle{plain}
\newtheorem{proposition}{Proposition}
\newtheorem{lemma}[proposition]{Lemma}
\newtheorem{theorem}[proposition]{Theorem}
\newtheorem{corollary}[proposition]{Corollary}
\theoremstyle{definition}
\newtheorem{definition}[proposition]{Definition}
\newtheorem{definition-proposition}[proposition]{Definition--Proposition}
\newtheorem{definition-theorem}[proposition]{Definition--Theorem}

\newtheorem{conjecture}[proposition]{Conjecture}

\newtheorem{remark}[proposition]{Remark}

\numberwithin{equation}{section}
\numberwithin{proposition}{section}

\usepackage{geometry}
\usepackage{lmodern}
\usepackage[nottoc]{tocbibind}

\title{Brylinski--Kostant filtrations and short $q$-analogues of weight multiplicity}
\author{Wen-Wei Li}
\date{}

\DeclareFieldFormat{postnote}{#1}	
\makeatletter
\renewcommand{\l@section}{\@dottedtocline{1}{1.5em}{2.0em}}
\renewcommand{\l@subsection}{\@dottedtocline{2}{4.0em}{3.0em}}
\makeatother

\begin{document}
\maketitle

\begin{abstract}
	We settle Panyushev's conjecture, in all simple algebraic groups with two root lengths, that the jump polynomial of the short-root Brylinski--Kostant filtration agrees with the short $q$-analogue of weight multiplicity under a vanishing condition.
\end{abstract}

\noindent{\footnotesize\textbf{Keywords} \quad Semisimple algebraic group, Weight multiplicity, $q$-analogue.}

\noindent{\footnotesize\textbf{2020 Mathematics Subject Classification} \quad 20G05 (Primary); 17B10, 22E46 (Secondary).}

\setcounter{tocdepth}{1}
\tableofcontents

\section{Introduction}\label{sec:intro}

\subsection{Background}
Let $G$ be a simple algebraic $\CC$-group endowed with a Borel pair $(B, T)$. Denote the set of roots (resp.\ $B$-positive roots) by $\Delta$ (resp.\ $\Delta^+$); denote the set of simple roots by $\Pi \subset \Delta^+$. Choose a root vector $e_\alpha \in 
\mathfrak{g}_\alpha \smallsetminus \{0\}$ for each $\alpha \in \Delta$, and let $e = \sum_{\alpha \in \Pi} e_\alpha$ be the sum of the simple root vectors. Put $\rho = \frac{1}{2}\sum_{\alpha \in \Delta^+}\alpha$ and $\ell(w)$ the length of $w \in \W = \W(G, T)$. Given a weight $\mu$, the \emph{Brylinski--Kostant filtration} on the weight space $V_\lambda^\mu$ of an irreducible $G$-module $V_\lambda$ of highest weight $\lambda$ is given by
\[ J_e^p(V_\lambda^\mu) = \{v \in V_\lambda^\mu : e^{p+1}v = 0 \} \]
where $p \geq 0$; we put $J_e^{-1}(V_\lambda^\mu) = 0$ by convention. Introduce a variable $q$. For $B$-dominant weights $\mu$, the \emph{jump polynomial} of this filtration is
\[ r^\mu_\lambda(q) \coloneqq \sum_{p \geq 0} \dim \frac{J_e^p(V_\lambda^\mu)}{J_e^{p-1}(V_\lambda^\mu)} q^p. \]

On the other hand, write $\mathcal P_{\Delta^+, q}$ for Kostant's partition function (see Section \ref{sec:basic-def}), then Lusztig's \emph{$q$-analogue of weight multiplicity} is
\[ \mathfrak{m}_\lambda^\mu(q) \coloneqq \sum_{w \in \W} (-1)^{\ell(w)} \mathcal P_{\Delta^+, q}\left( w(\lambda+\rho)-(\mu+\rho) \right). \]

It is proven by R.\ Brylinski \cite[Theorem 3.4]{Bry89} when $G$ is of classical type, later extended to general $G$ by B.\ Broer \cite[Introduction]{Bro93} and reproven by Joseph--Letzter--Zelikson \cite[\S 5.6]{JLZ00} via an algebraic approach, that these two polynomials are equal: for dominant $\mu, \lambda$ as above, we have
\begin{equation*}
	r^\mu_\lambda(q) = \mathfrak{m}^\mu_\lambda(q).
\end{equation*}

In \cite{Pan10}, D.\ Panyushev considered a short-root analogue of this result, fitting into his general study of the combinatorics of short roots. To explain his conjecture, we shall assume that $G$ has two root lengths, which occurs exactly in the types $\mathrm{B}, \mathrm{C}, \mathrm{F}, \mathrm{G}$. Let $\Pi_{\mathrm{s}} \subset \Pi$ (resp.\ $\Ds^+ \subset \Delta^+$) be the subset of short simple roots (resp.\ short positive roots). Define
\begin{equation}\label{eqn:es}
	\es \coloneqq \sum_{\alpha \in \Pi_{\mathrm{s}}} e_\alpha.
\end{equation}
In contrast with $e$, the nilpotent element $\es$ is usually non-principal in $\mathfrak{g}$.

Let $H$ be the connected subgroup of $G$ generated by $T$ and the long-root subgroups; let $U(H)$ be the unipotent radical of $B \cap H$. For $V_\lambda$ as before and $H$-dominant $\mu$, endow the $H$-highest weight space $M_\lambda^\mu \coloneqq V_\lambda^{U(H), \mu}$ with the filtration
\[ J_{\es}^p(M_\lambda^\mu) = \{v \in M_\lambda^\mu : \es^{p+1}v = 0\} \]
for all $p \geq 0$, and define the jump polynomial $\rbar^\mu_\lambda(q)$ accordingly. 

On the other hand, there is also a natural short $q$-analogue $\mq_\lambda^\mu(q)$ of weight multiplicity, defined in Section~\ref{sec:basic-def}; see also \cite[\S 4]{Pan10}. It is a special instance of the \emph{generalized Kostka--Foulkes polynomials} $\mathfrak{m}^\mu_{\lambda, \Psi}(q)$ studied in \cite[\S 2 and \S 4]{Pan10}, for the special case $\Psi = \Ds^+$.

Panyushev \cite[\S 6.3]{Pan10} conjectured that, whenever $(\mu, \alpha^\vee) \geq -1$ for every short positive root $\alpha$, then
\[ \rbar^\mu_\lambda(q) = \mq^\mu_\lambda(q). \]
This can be seen as a short-root analogue of Brylinski's theorem. The condition on $\mu$ is exactly the vanishing condition of \cite[Theorem 4.10 (iv)]{Pan10}; it replaces the cohomological vanishing used in Brylinski's theorem.

\subsection{Conventions}\label{sec:notation}
The symbol $q$ is always an indeterminate for polynomials.

All algebraic groups, vector spaces and representations in this work are over $\CC$. The identity component of an algebraic group $G$ is denoted by $G^\circ$. For every finite-dimensional $G$-module $V$, we denote by $V^*$ its contragredient, and write $\langle \cdot, \cdot\rangle$ for the canonical pairing between $V^*$ and $V$; the $\Hom$-spaces in the category of $G$-modules are denoted by $\Hom_G$.

Lie algebras are written in $\mathfrak{gothic}$ fonts.

Let $G$ be a connected simple algebraic group of type $\mathrm{B}_n$, $\mathrm{C}_n$ with $n \geq 2$, $\mathrm{F}_4$, or $\mathrm{G}_2$. Fix a maximal torus $T$ of $G$ and let $\W$ be the resulting Weyl group. Fix a Borel subgroup $B = TU$ of $G$, where $U$ is the unipotent radical of $B$.

Write $\X = X^*(T)$ for the character lattice of $T$, and let $\Xp \subset \X$ be the subset of $B$-dominant weights. For $\lambda \in \Xp$, let $V_\lambda$ be the irreducible $G$-module of highest weight $\lambda$, which is the direct sum over $\mu \in \X$ of its weight spaces $V_\lambda^\mu$.

Let $\Delta \subset \X$ be the set of roots. For every $\alpha \in \Delta$, we will denote nonzero elements of the root subspace $\mathfrak{g}_\alpha \subset \mathfrak{g}$ by $e_\alpha$, called a root vector attached to $\alpha$.

The subset $\Delta^+ \subset \Delta$ of $B$-positive roots decomposes into
\[ \Delta^+ = \Ds^+ \sqcup \Dl^+. \]
Here $\Ds^+$ (resp.\ $\Dl^+$) is the subset of positive short (resp.\ long) roots in $\Delta^+$. The same decomposition holds for the set $\Delta^-$ of $B$-negative roots, and we put $\Ds = \Ds^+ \sqcup \Ds^-$ (resp.\ $\Dl = \Dl^+ \sqcup \Dl^-$).

Equip $\g$ with a non-degenerate $\W$-invariant bilinear form $(\cdot, \cdot)$, normalized so that $(\alpha, \alpha)=2$ for every long root $\alpha$. We use this form for the pairings between weights and coroots.
Write $\Pi \subset \Delta^+$ for the set of simple roots, $\Pi_{\mathrm{s}}$ for its short elements, and $\lt$ for the short dominant root.

For each root $\alpha$, denote its coroot by $\alpha^\vee = 2\alpha/(\alpha,\alpha)$; in particular, $(\alpha, \alpha^\vee) = 2$.

For $\nu \in \X$, let $\CC_\nu$ be the one-dimensional $B$-module of character $\nu$, trivial on $U$. For a closed subgroup $P \subset G$ and a $P$-module $E$, let $G\overset{P}{\times} E$ be the quotient of $G \times E$ by $(gp,e) \sim (g,pe)$ for $p \in P$, and write $[g, e]$ for the class of $(g,e)$; define the associated vector bundle over $G/P$ by
\[ \mathcal L_{G/P}(E) \coloneqq G \overset{P}{\times} E. \]

\subsection{Basic definitions}\label{sec:basic-def}
We now give the precise definitions for the objects appearing in this work.

Let $\Vlt$ be the irreducible $G$-module of highest weight $\lt$, called the \emph{little adjoint module}. By \cite[Lemma 4.1]{Pan10}, its set of nonzero weights is $\Ds$, and each short-root weight space is one-dimensional.

\begin{definition}
	Put
	\[ N \coloneqq \bigoplus_{\eta\in\Ds^+}\Vlt^\eta. \]
	It is a $B$-stable subspace of $\Vlt$, and $\dim N = |\Ds^+|$.
\end{definition}

For $y \in \Vlt$, write $B_y$ for the stabilizer of $y$ in $B$.

\begin{definition}
	Let $H$ be the connected subgroup generated by $T$ and the long-root subgroups. Its root system is $\Dl$, and $B_H = B \cap H$ is a Borel subgroup of $H$. Let $U(H)$ be the unipotent radical of $B_H$, and let $\XpH$ be the set of $B_H$-dominant weights.
	
	Let $\Ws$ be the subgroup of $\W$ generated by the short simple reflections.
\end{definition}

For $\lambda \in \Xp$ and $\mu \in \X$, define
\[ M_\lambda^\mu \coloneqq V_\lambda^{U(H),\mu} = V_\lambda^{U(H)}\cap V_\lambda^\mu. \]
Here $V_\lambda^{U(H)}$ is the space of $U(H)$-invariant vectors.

\begin{definition}\label{def:jump-polynomial}
	Let $\lambda \in \Xp$ and $\mu \in \X$. For all $p \geq 0$, put
	\[ J_{\es}^p(M_\lambda^\mu)=\{v\in M_\lambda^\mu: \es^{p+1}v = 0\} \]
	where $\es$ is as in \eqref{eqn:es}, and define the jump polynomial
	\begin{equation*}
		\rbar_\lambda^\mu(q) = \sum_{p \geq 0} \dim \frac{J_{\es}^p(M_\lambda^\mu)}{J_{\es}^{p-1}(M_\lambda^\mu)}q^p
	\end{equation*}
	where $J_{\es}^{-1}(M_\lambda^\mu) = 0$ by convention.
\end{definition}

If $\eta$ is in the root lattice, write $\eta = \sum_{\alpha \in \Pi} c_\alpha \alpha$ and define its height by $\hgt(\eta) = \sum_{\alpha \in \Pi} c_\alpha$. For a multi-set $\Psi$ of roots and $\nu \in \X$, define the partition function
\[ \mathcal P_{\Psi,q}(\nu) \coloneqq \sum_{\substack{(n_\alpha)_\alpha \in (\Z_{\geq 0})^\Psi \\ \nu = \sum_{\alpha \in \Psi} n_\alpha \alpha }} q^{\sum_{\alpha \in \Psi} n_\alpha}. \]

\begin{definition}\label{def:short-q}
	Let $\lambda \in \Xp$ and $\mu \in \X$. The short $q$-analogue of weight multiplicity is
	\begin{equation*}
		\mq_\lambda^\mu(q) = \sum_{w \in \W} (-1)^{\ell(w)} \mathcal{P}_{\Ds^+, q} \left(w(\lambda + \rho) - (\mu + \rho) \right).
	\end{equation*}
\end{definition}

\subsection{Main results and strategy}
Retain the notation from \S\ref{sec:basic-def}. The main results impose the following condition on $\mu \in \XpH$:
\begin{equation}\label{eqn:mu-vanishing}\tag{P}
	\forall \alpha \in \Ds^+, \; (\mu, \alpha^\vee) \geq -1.
\end{equation}

The following is \cite[Conjecture 6.4]{Pan10} with the vanishing conditions spelled out.

\begin{conjecture}[D.\ I.\ Panyushev]\label{conj:main}
	Let $G$ be a connected simple algebraic group of type $\mathrm{B}_n$, $\mathrm{C}_n$ with $n\ge2$, $\mathrm{F}_4$, or $\mathrm{G}_2$. For every $\lambda \in \Xp$ and every $\mu \in \XpH$ satisfying \eqref{eqn:mu-vanishing}, we have
	\[ \rbar_\lambda^\mu(q) = \mq_\lambda^\mu(q). \]
\end{conjecture}

\begin{theorem}[= Theorem~\ref{thm:main}]\label{thm:main-intro}
	Conjecture~\ref{conj:main} is true.
\end{theorem}

In particular, the coefficients of $\mq_\lambda^\mu(q)$ are non-negative integers under these assumptions; this property has already been established in \cite[Theorem 4.10]{Pan10}.

As in \cite{Bry89, Bro93, Pan10}, our approach is mainly geometric, hinging ultimately upon vanishing theorems for coherent cohomologies. The proof comprises three steps. First, the growth filtration on $\mathrm{H}^0(G/B_H,\cL_\mu)$ evaluates to $J_{\es}^\bullet(M_\lambda^\mu)$. Second, an affine-bundle model identifies $G/B_H$ with $G\overset{B}{\times}(x+N)$ for a suitable $x\in\Vlt^H$. Lemma~\ref{lem:string} and the spanning arguments of Section~\ref{sec:density} prove that the $B$-orbit of $v=\es x$ is dense in $N$, which implies equality of growth degree and fiber degree. Third, Brylinski's symbol map and Panyushev's vanishing theorem identify the resulting graded pieces with the symmetric-power pieces computing $\mq_\lambda^\mu(q)$.

Except the case-by-case discussion in Section~\ref{sec:density}, all arguments are uniform.

\subsection{Layout}
Section~\ref{sec:growth} defines the growth filtration and determines its multiplicity spaces. Section~\ref{sec:affine} constructs the affine-bundle model, and Section~\ref{sec:density} proves the required orbit density. Section~\ref{sec:comparison} compares growth and fiber degrees. Section~\ref{sec:cohomology} establishes the symbol isomorphism and proves Theorem \ref{thm:main}. Finally, Section~\ref{sec:consequences} derives certain consequences.

\subsection{Acknowledgements}
The author is grateful to StepFun Intelligence Co., Ltd. in Shanghai for providing access to their Step 5 model through the StepThesis Project.

\subsection{Declarations}
\paragraph*{Use of AI}
The proof was initially obtained through interactions, within the ZCode harness, with the large language models Kimi K3.1 Pro and Step 5. The author then substantially revised the resulting draft, and takes full responsibility for the present work. Specifically, the affine-bundle construction is due to Kimi K3.1 Pro; the remaining arguments are largely due to Step 5.

\paragraph*{Funding}
This research is supported by the National Natural Science Foundation of China, Grant Numbers 11922101 and 12321001.

\paragraph*{Data Availability}
No datasets were generated or analyzed during the current study.

\paragraph*{Conflict of Interest}
The author declares no conflict of interest.

\section{The growth filtration}\label{sec:growth}
In this section we define the growth filtration and prove that evaluation at $B_H$ recovers the Brylinski--Kostant filtration defined via $\es$.

Let $\mu \in \X$. Put $X = G/B_H$ and define the line bundle
\[ \cL_\mu\coloneqq\mathcal L_X(\CC_{-\mu}). \]
Here $\CC_{-\mu}$ is regarded as a $B_H$-module by restriction from $B$, so $\cL_\mu$ is the pullback of $\mathcal L_{G/B}(\CC_{-\mu})$ along
\[ \pi_X: X \to G/B. \]
For every $g \in G$, the fiber of $\pi_X$ over $gB$ is $X_{gB} \coloneqq gB/B_H$. Left translation by $g^{-1}$ identifies $X_{gB}$ with $B/B_H$, and gives the trivialization
\begin{equation}\label{eqn:fiber-trivialization}
	\begin{aligned}
		\cL_\mu|_{X_{gB}} & \xrightarrow{\sim} (B/B_H) \times \CC_{-\mu} \\
		[gb, z] & \mapsto (bB_H, bz),
	\end{aligned}
\end{equation}
where $b \in B$ and $z \in \CC_{-\mu}$.

\begin{definition}\label{def:sections}
	Given $\mu \in \X$, set $S_\mu \coloneqq \mathrm{H}^0(X, \cL_\mu)$.
\end{definition}

Frobenius reciprocity gives
\begin{equation}\label{eqn:sections}
	\Hom_G(V_\lambda^*, S_\mu) \simeq \Hom_{B_H}(V_\lambda^*,\CC_{-\mu}) \simeq M_\lambda^\mu.
\end{equation}
Indeed, the first isomorphism is Frobenius reciprocity, namely by evaluation at $B_H \in X$. To explain the second one, let $f \in \Hom_{B_H}(V_\lambda^*,\CC_{-\mu})$. Since $f$ is $T$-equivariant with values in $\CC_{-\mu}$, we have $f(w^*) =0$ for all $w^* \in (V_\lambda^*)^\eta$ and $\eta \neq -\mu$. Thus $f(w^*) = \langle w^*, \ell\rangle$ for a unique $\ell \in V_\lambda^\mu$. The $U(H)$-invariance of $f$ is equivalent to $\ell\in V_\lambda^{U(H)}$. Hence we obtain $\Hom_{B_H}(V_\lambda^*,\CC_{-\mu}) \simeq M_\lambda^\mu$.

In what follows, the exponential map $\exp: \mathfrak{g} \to G$ will only be applied to the nilpotent locus, on which it is a morphism between algebraic varieties.

\begin{definition}[Growth curve]\label{def:growth}
	For $g \in G$, consider the curve in $X$
	\[ \gamma_g(t) = g \exp(t\es) B_H, \quad t \in \CC. \]
	Because $\exp(t\es) \in U$, this curve lies in a single fiber of $\pi_X$. In the trivialization \eqref{eqn:fiber-trivialization}, if $s \in S_\mu$, then $t \mapsto s(\gamma_g(t))$ is a regular function on $\A^1$, i.e.\ a polynomial in $t$. Its \emph{degree at infinity}, denoted $\deg_\infty$, is its degree in $t$, with $\deg_\infty 0 = -\infty$; this is the degree in Brylinski's terminology \cite[(4.1)]{Bry89}. Define
	\begin{equation}\label{eqn:growth}
		D^{\leq p}S_\mu \coloneqq \left\{ s \in S_\mu : \forall g \in G, \; \deg_\infty s(\gamma_g(t))\le p \right\}.
	\end{equation}
	Set $D^{\leq -1} S_\mu = 0$.
\end{definition}

For $a \in G$ and $s \in S_\mu$, define $a \cdot s$ by $(a \cdot s)(gB_H) = a \cdot s(a^{-1} gB_H)$, where the outer $a$-action transports the fibers of $\cL_\mu$. Equivariance gives
\[ (a\cdot s)(\gamma_g(t))=a\cdot s(\gamma_{a^{-1}g}(t)). \]
As $g$ ranges over $G$, so does $a^{-1}g$, which proves $G$-stability of the filtration.

\begin{proposition}\label{prop:evaluation}
	Under the identification \eqref{eqn:sections}, evaluation at $B_H$ (as a point of $X$) induces an isomorphism
	\[ \Hom_G(V_\lambda^*, D^{\le p}S_\mu) \simeq J_{\es}^p(M_\lambda^\mu). \]
\end{proposition}
\begin{proof}
	Fix $\psi\in\Hom_G(V_\lambda^*,S_\mu)$. For each $w^*\in V_\lambda^*$, the element $\psi(w^*)$ is a global section of $\cL_\mu$, thus its value at $gB_H$ is a class $[g, z] \in G \overset{B_H}{\times} \CC_{-\mu}$ with $z \in \CC_{-\mu}$. Let $c$ be a generator of $\CC_{-\mu}$. By the discussion after \eqref{eqn:sections}, there is a unique vector $\ell\in M_\lambda^\mu$ such that
	\[ \psi(w^*)(B_H) = [1, \langle w^*, \ell \rangle c] \quad (w^* \in V_\lambda^*). \]

	We first compute $\psi(w^*)$ at an arbitrary point $gB_H$. Equivariance of $\psi$ gives $\psi(w^*) = g \cdot \psi(g^{-1}w^*)$, hence
	\begin{equation*}
		\psi(w^*)(gB_H) = g \cdot \underbracket{\left( \psi(g^{-1}w^*)(B_H) \right)}_{= [1, \langle g^{-1}w^*,\ell\rangle c]} = [g, \langle w^*, g\ell \rangle c],
	\end{equation*}
	where we used $\langle g^{-1}w^*, \ell\rangle = \langle w^*, g\ell\rangle$.

	Restricting \eqref{eqn:fiber-trivialization} along $\gamma_g$, projecting to the second component and using the triviality of the action of $\exp(t\es)\in U$ on $\CC_{-\mu}$, we obtain
	\[ [g\exp(t\es),z] \mapsto \exp(t\es)z = z \quad (z \in \CC_{-\mu}). \]
	Hence $\psi(w^*)(\gamma_g(t))$ becomes the polynomial
	\[ \langle w^* , g\exp(t\es)\ell \rangle = \sum_{k \geq 0} \frac{t^k}{k!} \langle w^*, g\es^k\ell \rangle. \]
	If $\es^{p+1} \ell = 0$, then the sum terminates at $k = p$, so $\psi(w^*)$ has growth degree at most $p$ for all $g$ and $w^*$.

	Conversely, suppose that $\psi(w^*)$ has growth degree at most $p$ for every $g\in G$ and every $w^*\in V_\lambda^*$. Taking $g=1$ in the polynomial expansion gives $\langle w^*, \es^k\ell \rangle = 0$ for all $k \geq p+1$ and all $w^* \in V_\lambda^*$. Hence $\es^{p+1}\ell=0$.

	Finally, $\psi$ takes values in $D^{\le p}S_\mu$ exactly when every section $\psi(w^*)$ has growth degree at most $p$. The preceding polynomial expansion says this is exactly the condition $\ell \in J_{\es}^p(M_\lambda^\mu)$. Since evaluation at $B_H$ identifies $\psi$ with $\ell$ by \eqref{eqn:sections}, we obtain $\Hom_G(V_\lambda^*, D^{\le p}S_\mu) \simeq J_{\es}^p(M_\lambda^\mu)$ as desired.
\end{proof}

\section{An affine-bundle model}\label{sec:affine}
In this section we identify $G/B_H$ with an affine bundle over $G/B$ and express its growth curves as affine lines. The construction uses Panyushev's description of the little adjoint module and its zero-weight space in \cite{Pan12}.

Let $G^{(\mathrm s)}$ be the subgroup generated by the short simple root subgroups and let $\mathfrak{g}^{(\mathrm s)}$ be its Lie algebra. Let $\Delta(\Pi_{\mathrm s})$ be the root subsystem generated by $\Pi_{\mathrm s}$. Panyushev identifies the adjoint $G^{(\mathrm s)}$-module with a $G^{(\mathrm s)}T$-submodule of $\Vlt$ in \cite[Lemma 3.4]{Pan12}. Choose such an embedding
\begin{equation}\label{eqn:embedding}
	\Phi: \mathfrak{g}^{(\mathrm s)} \hookrightarrow \Vlt.
\end{equation}
The zero-weight space of $\Vlt$ is $\Vlt^H$; see \cite[Theorem 3.1(i)]{Pan12}.

By $T$-equivariance, $\Phi$ maps the Cartan subalgebra $\mathfrak{t} \cap \mathfrak{g}^{(\mathrm s)}$ into $\Vlt^H$. Since $\Phi$ is injective, $\dim(\mathfrak{t} \cap \mathfrak{g}^{(\mathrm s)}) = \#\Pi_{\mathrm s}$, and $\dim \Vlt^H = \#\Pi_{\mathrm s}$ by \cite[Proposition 2.2(ii)]{Pan12}, this inclusion is an isomorphism; see also \cite[proof of Lemma 3.4]{Pan12}.

\begin{definition-proposition}\label{def:canonical-point}
	Choose $\hs \in \mathfrak{t} \cap \mathfrak{g}^{(\mathrm s)}$ with $\alpha(\hs) = 1$ for all $\alpha \in \Pi_{\mathrm s}$, and define
	\begin{align*}
		x & \coloneqq \Phi(\hs) \in \Vlt^H, \\
		v & \coloneqq \es x, \\
		A & \coloneqq x + N.
	\end{align*}
	Then
	\[ e_\eta x \neq 0 \quad (\eta \in \Ds^+), \quad B \cdot x = A, \quad B_x = B_H. \]
\end{definition-proposition}
\begin{proof}
	By \cite[Theorem 3.1 (ii)]{Pan12} and its proof, each $\eta \in \Ds$ defines a hyperplane
	\[ \mathcal{H}_\eta \coloneqq \ker \left[ e_\eta|_{\Vlt^H}: \Vlt^H \to \Vlt \right]. \]
	By \cite[Proposition 3.5 (3)]{Pan12},
	\begin{equation}\label{eqn:hyperplanes}
		\{\mathcal{H}_\eta: \eta \in \Ds^+\} = \left\{ \ker \left( e_\alpha|_{\Vlt^H} \right): \alpha \in \Delta(\Pi_{\mathrm s})^+ \right\}.
	\end{equation}

	For every $\alpha \in \Delta(\Pi_{\mathrm s})^+$, the equivariance of $\Phi$ gives
	\begin{align*}
		e_\alpha x & = \Phi([e_\alpha, \hs]) = -\alpha(\hs) \Phi(e_\alpha) \\
		& = -\hgt(\alpha) \Phi(e_\alpha) \neq 0.
	\end{align*}
	Here $\alpha(\hs) = \hgt(\alpha)$ because $\beta(\hs) = 1$ for every $\beta \in \Pi_{\mathrm s}$. Hence $e_\eta x \neq 0$ for every $\eta \in \Ds^+$ by \eqref{eqn:hyperplanes}.

	We next prove $U \cdot x = A$. Since $x \in \Vlt^H$, every positive long-root vector annihilates $x$. For $u \in U$, expanding its root-vector factors shows that every nonzero weight component of $(u-1)x$ has weight $\sum_{\alpha \in \Delta^+} m_\alpha \alpha$, where $m_\alpha \in \Z_{\geq 0}$ and $\sum_{\alpha \in \Delta^+} m_\alpha > 0$. The weights of $\Vlt$ are $\{0\} \cup \Ds$, so positivity forces this weight into $\Ds^+$. Hence
	\[ ux = x + (u-1)x \in x + N = A. \]
	Moreover,
	\[ \bigoplus_{\eta \in \Ds^+} \CC e_\eta x = N \]
	because the vectors are nonzero of distinct weights $\eta$. Thus the differential at $x$ of the orbit map $U \to A$ is surjective, so $U \cdot x$ is open in $A$. Being an orbit under the action of a unipotent group on an affine variety, $U \cdot x$ is also closed. Since $A$ is irreducible, $U \cdot x = A$.

	Put $U_x \coloneqq U \cap B_x$. Since $x$ is fixed by $T$ and $H$, we have $B_x = TU_x$ and $U(H) \subset U_x$. The orbit map $U \to A$ gives
	\[ \dim U_x = \dim U - \dim N = \dim U(H). \]
	Hence $U(H) = (U_x)^\circ$. Since $U_x$ is a unipotent algebraic group, we obtain $U(H) = U_x$ as unipotent groups are connected in characteristic zero. It follows that
	\begin{equation*}
		B \cdot x = A, \quad B_x = TU_x = TU(H) = B_H.
	\end{equation*}
	This concludes the proof.
\end{proof}

\begin{remark}\label{rem:full-stabilizer}
	Let $G_x$ denote the stabilizer of $x$ in $G$. By Definition--Proposition~\ref{def:canonical-point} and \cite[Proposition 3.3 (i)]{Pan12}, $x$ lies in none of the hyperplanes $\mathcal{H}_\eta = \mathcal{H}_{-\eta}$ for $\eta \in \Ds$. The proof of \cite[Theorem 3.1 (ii)]{Pan12} therefore gives $(G_x)^\circ = H$, so $G_x \subset N_G(H)$. The proof of \cite[Theorem 3.1 (iii)]{Pan12} gives
	\[ N_G(H)/H = N_G(T)H/H \simeq N_G(T)/N_H(T) \simeq \W/\Wl \simeq \Ws, \]
	where $\Wl$ is the Weyl group of $H$. By the proof of \cite[Lemma 3.4]{Pan12}, $\Phi|_{\mathfrak{t} \cap \mathfrak{g}^{(\mathrm s)}}$ is $\Ws$-equivariant, where $\Ws$ acts on $\Vlt^H$ through $N_G(H)/H$ and on $\mathfrak{t} \cap \mathfrak{g}^{(\mathrm s)}$ by the reflection representation. The image of $G_x$ in $\Ws$ fixes $x = \Phi(\hs)$, hence fixes $\hs$. If $w \in \Ws$ and $w \neq 1$, then $w^{-1}\alpha = -\beta$ for some $\alpha \in \Pi_{\mathrm s}$ and $\beta \in \Delta(\Pi_{\mathrm s})^+$, so
	\[ \alpha(w\hs) = -\beta(\hs) = -\hgt(\beta) < 0, \quad \alpha(\hs) = 1. \]
	Hence $w\hs \neq \hs$, so the image of $G_x$ in $\Ws$ is trivial and $G_x = H$.
\end{remark}

\begin{definition}\label{def:affine-bundle}
	Let $p:\mathcal{A} \to Y$ be a locally trivial algebraic fiber bundle, and let $\mathcal{M}$ be a vector bundle over $Y$. An \emph{affine-bundle structure} on $p$ with \emph{translation-vector bundle} $\mathcal{M}$ means an action over $Y$
	\begin{align*}
		\mathcal{M} \underset{Y}{\times} \mathcal{A} & \to \mathcal{A} \\
		(m, a) & \mapsto a + m,
	\end{align*}
	which is fiberwise free and transitive.
\end{definition}

The pair $(\mathcal{A}, \mathcal{M})$ above is also the one in Brylinski's definition of an affine bundle \cite[\S 4]{Bry89}.

\begin{proposition}\label{prop:induced-affine-bundle}
	Define the vector bundle $Z_{\mathrm{s}} \coloneqq G \overset{B}{\times} N$ over $G/B$. For $x$, $v$, and $A$ in Definition--Proposition~\ref{def:canonical-point}, there is an affine bundle
	\begin{align*}
		\pi_{\mathrm{s}}: G \overset{B}{\times} A & \to G/B \\
		[g, bx] & \mapsto gB,
	\end{align*}
	with translation-vector bundle $Z_{\mathrm{s}}$ in the sense of Definition~\ref{def:affine-bundle}. Moreover,
	\begin{equation}\label{eqn:induction}
		\begin{aligned}
			G \overset{B}{\times} A & \rightiso G/B_H \\
			[g, bx] & \mapsto gbB_H \\
			[g, x] & \mapsfrom gB_H,
		\end{aligned}
	\end{equation}
	and for all $t \in \CC$,
	\[ v = -\sum_{\alpha \in \Pi_{\mathrm s}} \Phi(e_\alpha), \quad \es^2 x = 0, \quad \exp(t\es)x = x + tv. \]
\end{proposition}
\begin{proof}
	We first identify the total space $G \overset{B}{\times} A$ with $G/B_H$, then apply the general construction of \cite[Fact 4.7]{Bry89} to $\pi_{\mathrm{s}}$.

	Since $B \cdot x = A$ and $B_x = B_H$ by Definition--Proposition~\ref{def:canonical-point}, the maps in \eqref{eqn:induction} are well-defined and mutually inverse. The composition of $G \overset{B}{\times} A \rightiso G/B_H \to G/B$ is $\pi_{\mathrm{s}}$.

	The affine-space structure $N \times A \to A$ is $(n, a) \mapsto a + n$. For $b \in B$ and $n \in N$,
	\[ b(x+n) = x + (bx-x) + bn, \quad bx-x \in N. \]
	Thus the $B$-action on $A$ is affine with linear part $n \mapsto bn$. In the terminology of \cite[\S 4]{Bry89}, $(A, N)$ is an affine $B$-space. Applying Fact 4.7 in \textit{loc.\ cit.} to this affine $B$-space shows that $\pi_{\mathrm{s}}$ is an affine bundle with translation-vector bundle
	\begin{equation}\label{eqn:translation-bundle}
		Z_{\mathrm{s}} = G \overset{B}{\times} N \to G/B,
	\end{equation}
	whose fiberwise translation action is
	\begin{align*}
		Z_{\mathrm s} \underset{G/B}{\times} \left( G \overset{B}{\times} A \right) & \to G \overset{B}{\times} A \\
		([g, n], [g, a]) & \mapsto [g, a+n].
	\end{align*}
	This is readily seen to be well-defined, free and transitive on every fiber.

	Finally, for all $\alpha \in \Pi_{\mathrm s}$, the calculation in the proof of Definition--Proposition~\ref{def:canonical-point} gives $e_\alpha x = -\Phi(e_\alpha)$. Consequently
	\[ v = -\sum_{\alpha \in \Pi_{\mathrm s}} \Phi(e_\alpha), \quad \es^2 x = \Phi([\es, -\es]) = 0. \]
	In turn, this yields $\exp(t\es)x = x + tv$.
\end{proof}

\begin{proposition}\label{prop:growth-lines}
	For every $g \in G$, the inverse of the isomorphism \eqref{eqn:induction} sends the growth curve $\gamma_g$ of Definition~\ref{def:growth} to
	\[ t \mapsto [g, \exp(t\es)x] = [g, x+tv] \in G \overset{B}{\times} A. \]
	In particular, every growth curve is an affine line in a fiber of $\pi_{\mathrm{s}}$.
\end{proposition}
\begin{proof}
	The inverse in \eqref{eqn:induction} sends $gB_H$ to $[g, x]$. It remains to apply the final equation from Proposition \ref{prop:induced-affine-bundle}.
\end{proof}

\section{Density of the orbit of \texorpdfstring{$v$}{v}}\label{sec:density}
In this section we consider the \emph{differentiation map} given by
\begin{align*}
	\mathcal{D}_v: \mathfrak{b} & \to N \\
	\xi & \mapsto \xi v,
\end{align*}
where $v$ is as in Definition--Proposition~\ref{def:canonical-point}. The arguments depend on the type of $G$. We proceed in steps.

\begin{lemma}\label{lem:string}
	Let $\alpha \in \Pi_{\mathrm s}$ and $\beta \in \Delta^+$. If $\alpha + \beta$ is a weight of $\Vlt$, then
	\[ e_\beta \Phi(e_\alpha) \neq 0. \]
\end{lemma}
\begin{proof}
	To begin with, extend the chosen root vector $e_\beta$ to an $\mathfrak{sl}_2$-triple $(e_\beta, f_\beta, h_\beta)$ in which $h_\beta$ corresponds to $\beta^\vee$ under the invariant form, and denote by $\mathfrak{sl}_2(\beta)$ the Lie subalgebra it spans.
	
	Regard $\Vlt$ as an $\mathfrak{sl}_2(\beta)$-module and decompose it into a direct sum of irreducibles. Suppose that $e_\beta$ vanishes on $\Vlt^\alpha$; we shall deduce a contradiction. A nonzero vector killed by $e_\beta$ has only highest-weight components, so its $h_\beta$-eigenvalue is nonnegative. Hence $(\alpha, \beta^\vee) \geq 0$.

	Take $u \in \Vlt^{\alpha+\beta} \smallsetminus \{0\}$. Each nonzero component $u_i$ in an irreducible summand has $h_\beta$-eigenvalue
	\[ (\alpha + \beta, \beta^\vee) = (\alpha, \beta^\vee) + 2 > 0, \]
	so $u_i$ is not a lowest-weight vector, and $e_\beta f_\beta u_i$ is a nonzero scalar multiple of $u_i$. Hence $e_\beta f_\beta u \neq 0$. But $f_\beta u \in \Vlt^\alpha$, contradicting the vanishing of $e_\beta$ on $\Vlt^\alpha$.
	
	Therefore $e_\beta: \Vlt^\alpha \to \Vlt^{\alpha+\beta}$ is nonzero. Since $\Vlt^\alpha$ is one-dimensional and $\Phi(e_\alpha)$ is a nonzero vector of weight $\alpha$, the asserted non-vanishing follows.
\end{proof}

For $w \in \Vlt$ and $\gamma \in \Ds^+$, write $w^\gamma$ for the weight-$\gamma$ component of $w$. For $\beta \in \Delta^+$, we have
\[ e_\beta v = -\sum_{\alpha \in \Pi_{\mathrm s}} e_\beta \Phi(e_\alpha). \]
Since $\Phi(e_\alpha)$ has weight $\alpha$, we deduce
\begin{equation}\label{eqn:component}
	(e_\beta v)^\gamma =
	\begin{cases}
		-e_\beta \Phi(e_\alpha) \neq 0 & \text{if $\gamma = \alpha + \beta$ with $\alpha \in \Pi_{\mathrm s}$}, \\
		0 & \text{if $\gamma - \beta \notin \Pi_{\mathrm s}$},
	\end{cases}
\end{equation}
where the non-vanishing in the first case follows from Lemma~\ref{lem:string}.

\begin{lemma}\label{lem:torus-directions}
	The image of $\mathcal{D}_v(\mathfrak{t})$ contains $\bigoplus_{\alpha \in \Pi_{\mathrm s}} \Vlt^\alpha$.
\end{lemma}
\begin{proof}
	For every $\alpha \in \Pi_{\mathrm s}$ and $h \in \mathfrak{t}$, we have
	\[ (hv)^\alpha = -\alpha(h) \Phi(e_\alpha) \]
	and $\Phi(e_\alpha) \neq 0$. Since the roots $\alpha \in \Pi_{\mathrm s}$ are linearly independent, there is an $h \in \mathfrak{t}$ with any prescribed values $\alpha(h)$. The assertion follows.
\end{proof}

The following type-by-type arguments use only the weight decomposition $N = \bigoplus_{\eta \in \Ds^+} \Vlt^\eta$, the one-dimensionality of its summands, \eqref{eqn:component}, and the explicit short-root combinatorics of each type. In the explicit root systems below, $\varepsilon_i$ denotes the standard coordinate vector as in \cite[p.~42]{Hu90}; root vectors remain $e_\alpha$.

\begin{lemma}\label{lem:span-bg}
	In types $\mathrm{B}_n$ and $\mathrm{G}_2$, the vectors $e_\beta v$ with $\beta \in \Delta^+$ span the non-simple weight lines of $N$.
\end{lemma}
\begin{proof}
	In type $\mathrm{B}_n$, the short simple root is $\alpha_n = \varepsilon_n$, and $\Ds^+ = \{\varepsilon_1, \ldots, \varepsilon_n\}$. For $1 \leq i < n$, put $\beta_i = \varepsilon_i - \varepsilon_n \in \Delta^+$. Then $\varepsilon_i = \alpha_n + \beta_i$. Since $\Pi_{\mathrm s} = \{\alpha_n\}$, from \eqref{eqn:component} we obtain
	\[ e_{\beta_i} v = -e_{\beta_i} \Phi(e_{\alpha_n}) \in \Vlt^{\varepsilon_i} \smallsetminus \{0\}. \]
	Thus these vectors span the non-simple weight lines.

	In type $\mathrm{G}_2$, take $\alpha_1$ short and $\alpha_2$ long. The non-simple positive short roots are $\alpha_1 + \alpha_2$ and $2\alpha_1 + \alpha_2$. Since $\Pi_{\mathrm s} = \{\alpha_1\}$, from \eqref{eqn:component} we obtain
	\[ e_{\alpha_2} v \in \Vlt^{\alpha_1 + \alpha_2} \smallsetminus \{0\},
	\quad
	e_{\alpha_1 + \alpha_2} v \in \Vlt^{2\alpha_1 + \alpha_2} \smallsetminus \{0\}. \]
	These two vectors span the non-simple weight lines.
\end{proof}

\begin{lemma}\label{lem:span-c}
	In type $\mathrm{C}_n$, the vectors $e_\beta v$ with $\beta \in \Delta^+$ span the non-simple weight lines of $N$.
\end{lemma}
\begin{proof}
	The short simple roots are
	\[ \alpha_i = \varepsilon_i - \varepsilon_{i+1} \quad (1 \leq i \leq n-1). \]
	The non-simple positive short roots are the \emph{difference roots} $\varepsilon_i - \varepsilon_j$ with $j-i \geq 2$ and the \emph{sum roots} $\varepsilon_i + \varepsilon_j$ with $i < j$. Their weight lines give a direct-sum decomposition of the non-simple part of $N$; we treat these two types of roots separately.

	First consider a difference root $\gamma = \varepsilon_i - \varepsilon_j$, and put $\beta = \varepsilon_{i+1} - \varepsilon_j \in \Delta^+$. Then $\gamma = \alpha_i + \beta$. If $\alpha_k + \beta$ is a short root for some $k \neq i$, then $k = j$ and
	\[
	\alpha_j + \beta = \delta \coloneqq \varepsilon_{i+1} - \varepsilon_{j+1} \quad (j < n).
	\]
	Thus \eqref{eqn:component} gives
	\[
	e_\beta v \in \Vlt^\gamma \oplus \Vlt^\delta,
	\quad (e_\beta v)^\gamma \neq 0,
	\]
	where the second direct summand is absent when $j = n$. In the basis of difference-root weight lines, ordered by decreasing $j$, the matrix of these vectors is triangular: the only possible other component $\delta$ has ending index $j+1$, hence occurs earlier in the ordering. Its diagonal entries are nonzero, so these vectors span all the difference-root weight lines.

	Next consider a sum root $\gamma = \varepsilon_i + \varepsilon_j$, and put $\beta = \varepsilon_{i+1} + \varepsilon_j \in \Delta^+$. Again $\gamma = \alpha_i + \beta$. If $j = i+1$, then $\beta = 2\varepsilon_{i+1}$ is long, and $\alpha_i$ is the only short simple root whose sum with $\beta$ is a weight of $\Vlt$. Thus
	\[
	e_\beta v \in \Vlt^\gamma \smallsetminus \{0\}.
	\]
	If $j > i+1$, then the only other possible nonzero weight component of $e_\beta v$ is
	\[
	\delta \coloneqq \alpha_{j-1} + \beta = \varepsilon_{i+1} + \varepsilon_{j-1}.
	\]
	This is a short positive root exactly when $j-i \geq 3$; when $j = i+2$, it is the long root $2\varepsilon_{i+1}$, which is not a weight of $\Vlt$. Hence \eqref{eqn:component} gives
	\[
	e_\beta v \in \Vlt^\gamma \oplus \Vlt^\delta,
	\quad (e_\beta v)^\gamma \neq 0,
	\]
	with the second summand present only when $j-i \geq 3$. Define the \emph{gap} of $\gamma = \varepsilon_i + \varepsilon_j$ to be $j-i$. In the basis of sum-root weight lines, ordered by increasing gap, the matrix of these vectors is triangular: the only possible other component $\delta$ has gap $j-i-2$, hence occurs earlier in the ordering. Its diagonal entries are nonzero, so these vectors span all the sum-root weight lines. The two cases together span the non-simple weight lines of $N$.
\end{proof}

\begin{lemma}\label{lem:span-f}
	In type $\mathrm{F}_4$, the vectors $e_\beta v$ with $\beta \in \Delta^+$ span the non-simple weight lines of $N$.
\end{lemma}
\begin{proof}
	Define
	\[ a \coloneqq \alpha_3 = \varepsilon_4,
	\quad
	b \coloneqq \alpha_4 = \frac{1}{2}(\varepsilon_1 - \varepsilon_2 - \varepsilon_3 - \varepsilon_4), \]
	so that $\Pi_{\mathrm s} = \{a, b\}$. For $1 \leq i \leq 3$,
	\[ \varepsilon_i = a + \beta_i, \quad \beta_i \coloneqq \varepsilon_i - \varepsilon_4 \in \Dl^+. \]
	Since $\beta_i + b$ is not a root, \eqref{eqn:component} gives
	\[ e_{\beta_i} v = -e_{\beta_i} \Phi(e_a) \in \Vlt^{\varepsilon_i} \smallsetminus \{0\}. \]

	Define the \emph{half-roots} to be the roots
	\[ H_{s_2s_3s_4} \coloneqq \frac{1}{2} (\varepsilon_1 + s_2 \varepsilon_2 + s_3 \varepsilon_3 + s_4 \varepsilon_4), \quad s_2, s_3, s_4 \in \{\pm 1\}. \]
	They are positive because
	\[ H_{s_2s_3s_4} - b = \frac{1}{2} \sum_{i=2}^4 (s_i+1)\varepsilon_i \]
	is a nonnegative combination of the positive roots $\varepsilon_2, \varepsilon_3, \varepsilon_4$. Together with $\varepsilon_1, \varepsilon_2, \varepsilon_3, \varepsilon_4$, they exhaust $\Ds^+$. Since the desired assertion concerns the non-simple weight lines, the simple root $b = H_{---}$ is excluded. For each of the other seven half-roots, the following table gives $\gamma = \alpha + \beta$ with $\alpha \in \Pi_{\mathrm s}$ and $\beta \in \Delta^+$. It also gives the candidate other component $\beta + \alpha'$ from the other short simple root $\alpha'$.
	\[\begin{array}{|c|c|c|c|c|c|}\hline
		\gamma & \alpha & \beta = \gamma - \alpha & \alpha' & \beta + \alpha' & \text{type} \\ \hline
		H_{--+} & a & b & b & 2b & \text{not a root} \\
		H_{-+-} & b & \varepsilon_3 & a & \varepsilon_3+\varepsilon_4 & \text{long} \\
		H_{+--} & b & \varepsilon_2 & a & \varepsilon_2+\varepsilon_4 & \text{long} \\
		H_{-++} & a & H_{-+-} & b & \varepsilon_1-\varepsilon_2-\varepsilon_4 & \text{not a root} \\
		H_{+-+} & a & H_{+--} & b & \varepsilon_1-\varepsilon_3-\varepsilon_4 & \text{not a root} \\
		H_{++-} & b & \varepsilon_2+\varepsilon_3 & a & \varepsilon_2+\varepsilon_3+\varepsilon_4 & \text{not a root} \\
		H_{+++} & a & H_{++-} & b & \varepsilon_1-\varepsilon_4 & \text{long} \\
		\hline
	\end{array}\]
	In every row, $\beta + \alpha'$ is not a short root. Hence \eqref{eqn:component} gives
	\[
	e_\beta v = -e_\beta \Phi(e_\alpha) \in \Vlt^\gamma \smallsetminus \{0\}.
	\]
	These seven vectors span the non-simple half-root weight lines.
\end{proof}

\begin{theorem}\label{thm:density}
	For $v = \es x$ as in Definition--Proposition~\ref{def:canonical-point}, the map $\mathcal{D}_v: \mathfrak{b} \to N$ is surjective. Consequently, $\overline{B \cdot v} = N$.
\end{theorem}
\begin{proof}
	Lemma~\ref{lem:torus-directions} gives $\mathcal{D}_v(\mathfrak{t}) \supset \bigoplus_{\alpha \in \Pi_{\mathrm s}} \Vlt^\alpha$, whereas Lemmas~\ref{lem:span-bg}, \ref{lem:span-c}, and \ref{lem:span-f} show that $\mathcal{D}_v(\mathfrak{u})$ contains the remaining weight lines in all four types. Since $\mathfrak{b} = \mathfrak{t} \oplus \mathfrak{u}$, we see $\mathcal{D}_v$ is surjective. The orbit $B \cdot v$ is therefore open in the irreducible affine space $N$, thus dense.
\end{proof}

\section{Growth degree equals fiber degree}\label{sec:comparison}
In this section we compare the growth filtration of Definition~\ref{def:growth} with fiberwise polynomial degree. We use the affine bundle \eqref{eqn:induction} and Theorem~\ref{thm:density}.

Consider the affine bundle $\pi_{\mathrm{s}}: G \overset{B}{\times} A \to G/B$ and the vector bundle $\pi_Z: Z_{\mathrm s} \to G/B$ from Proposition~\ref{prop:induced-affine-bundle}. Note that $A = x+N$ is the fiber over $B \in G/B$. For all $\mu \in \X$, put $\mathcal F_\mu \coloneqq \mathcal L_{G/B}(\CC_{-\mu})$. Via \eqref{eqn:induction}, regard $S_\mu$ as the global sections of $\pi_{\mathrm{s}}^* \mathcal F_\mu$. The left $G$-action on $G \overset{B}{\times} A$ defines a $G$-action on these sections, agreeing with the action after Definition~\ref{def:growth}.

\begin{definition}\label{def:fiber-degree}
	For $p \geq 0$, let $\Gamma^{\le p} S_\mu$ be the subspace of sections whose restriction to every fiber of $\pi_{\mathrm{s}}$ has polynomial degree at most $p$, and put $\Gamma^{\le -1} S_\mu = 0$. For $q \geq 0$ and $s \in \Gamma^{\le q} S_\mu$, let $\sigma_q(s)$ be its degree-$q$ fiberwise homogeneous component, called its \emph{symbol} in the sense of \cite[\S 4]{Bry89}.
\end{definition}

Since $a \cdot [g,a'] = [ag,a']$ leaves the fiber coordinate unchanged, the fiber-degree filtration is $G$-stable.

The symbol is independent of the origin used to compute it. The symbol maps patch together over $G/B$ and give a $G$-equivariant map
\begin{equation}\label{eqn:top-symbol}
	\begin{gathered}
		\sigma_q: \Gamma^{\leq q} S_\mu \to \mathrm{H}^0 \left( G/B, \;\mathcal F_\mu \underset{\OO_{G/B}}{\otimes} \mathcal L_{G/B}(\Sym^q N^*) \right), \\
		\ker \sigma_q = \Gamma^{\le q-1} S_\mu
	\end{gathered}
\end{equation}
by \cite[\S 4]{Bry89}. On the fiber $A = x+N$ over $B \in G/B$, the symbol is a $\CC_{-\mu}$-valued homogeneous polynomial of degree $q$ in $n \in N$. Write $\sigma_q(s)(x+n)$ for its value at $x+n$.

For the vector bundle $Z_{\mathrm s}$, we have
\begin{equation}\label{eqn:pushforward}
	(\pi_Z)_* \OO_{Z_{\mathrm s}} = \bigoplus_{p \geq 0} \mathcal{L}_{G/B}(\Sym^p N^*)
\end{equation}
as $\OO_{G/B}$-modules.

\begin{lemma}\label{lem:filtrations}
	We have $\Gamma^{\leq p} S_\mu = D^{\leq p}S_\mu$ for all $p \geq 0$ and $\mu \in \X$.
\end{lemma}
\begin{proof}
	We first compare degrees on growth curves, then use density to control the top symbol. A fiber-homogeneous polynomial of degree $j$ restricts to degree at most $j$ on an affine line. By Proposition~\ref{prop:growth-lines}, every growth curve lies in an affine fiber, so
	\[ \Gamma^{\le p} S_\mu \subset D^{\le p} S_\mu. \]

	For the reverse inclusion, let $s \in D^{\le p} S_\mu \cap \Gamma^{\leq q} S_\mu$ with $q > p$; it suffices to prove $\sigma_q(s) = 0$. In the fiberwise trivialization \eqref{eqn:fiber-trivialization} with $g = 1$, write the restriction of $s$ to $A = x+N$ as
	\begin{equation*}
		s(x+n) = \sum_{j=0}^{q} f_j(n), \quad n \in N,
	\end{equation*}
	where $f_j: N \to \CC_{-\mu}$ is a homogeneous polynomial function of degree $j$. Thus $\sigma_q(s)(x+n) = f_q(n)$. For $b \in B$, Proposition \ref{prop:growth-lines} implies the translated growth curve is the line in the affine fiber given by
	\[ b(x+tv) = bx + t bv = x + (bx-x) + t bv. \]
	Since $bx - x \in N$, expansion of each $f_j$ about $bx-x$ gives
	\begin{equation}\label{eqn:line-expansion}
		s(bx+t bv)
		= \sum_{j=0}^{q} f_j(bx-x+t bv)
		= t^q f_q(bv) + \text{(lower terms in $t$)}.
	\end{equation}
	Definition~\ref{def:growth} gives $\deg_\infty s(\gamma_b(t)) \leq p$. The curve $\gamma_b$ lies in $X_B$, and in the trivialization \eqref{eqn:fiber-trivialization} with $g=1$ its value under $s$ is exactly $s(bx + t bv)$, since $\exp(t\es)$ acts trivially on $\CC_{-\mu}$. Hence the left-hand side of \eqref{eqn:line-expansion} has degree at most $p < q$. It follows that
	\[ \sigma_q(s)(x+bv) = f_q(bv) = 0 \quad (b \in B). \]
	Theorem~\ref{thm:density} implies $\overline{B \cdot v} = N$. Since $f_q$ is a polynomial, it follows that
	\[ \sigma_q(s)|_{x+N} = 0. \]

	To pass to the other fibers, let $a \in G$. The section $a \cdot s$ belongs to $D^{\leq p} S_\mu \cap \Gamma^{\leq q} S_\mu$ by $G$-stabilities of the growth filtration and the fiber-degree filtration. The calculation in \eqref{eqn:line-expansion} applies with $f_q = \sigma_q(a \cdot s)|_{x+N}$, showing
	\[ \sigma_q(a \cdot s)|_{x+N} = 0. \]
	Equivariance of the symbol map then gives $\sigma_q(s)|_{a^{-1} \cdot (x+N)} = 0$. Since $a \in G$ is arbitrary, $\sigma_q(s) = 0$, we obtain $D^{\le p} S_\mu \subset \Gamma^{\le p} S_\mu$, which proves the desired equality.
\end{proof}

\section{The symbol map and proof of the conjecture}\label{sec:cohomology}
For an increasing filtration $F^{\leq \bullet}$ on a vector space $V$, with $F^{\leq -1} V = 0$, write
\[ \gr_F^p V \coloneqq F^{\leq p} V / F^{\leq p-1} V \quad (p \geq 0). \]

Throughout, fix $\mu \in \XpH$. Let $\mathcal F_\mu$ be as in Section~\ref{sec:comparison} and define
\[ \cL_{Z_{\mathrm s}}(\CC_{-\mu}) \coloneqq \pi_Z^* \mathcal F_\mu. \]

Since $\pi_Z$ is affine, $R^j(\pi_Z)_* \OO_{Z_{\mathrm s}} = 0$ for $j \geq 1$. Affineness, the projection formula, and \eqref{eqn:pushforward} give a $\Z_{\geq 0}$-grading of $\mathrm{H}^i \left( Z_{\mathrm s}, \cL_{Z_{\mathrm s}}(\CC_{-\mu}) \right)$ for every $i \geq 0$, given by
\begin{equation}\label{eqn:pbw}
	\mathrm{H}^i \left( Z_{\mathrm s}, \cL_{Z_{\mathrm s}}(\CC_{-\mu}) \right)_p \simeq \mathrm{H}^i \left( G/B, \;\mathcal{F}_\mu \underset{\OO_{G/B}}{\otimes} \cL_{G/B}(\Sym^p N^*) \right)
\end{equation}
for all $p \in \Z_{\geq 0}$. These graded pieces are finite-dimensional.

\begin{lemma}\label{lem:symbol-criterion}
	For every $p \geq 0$, the symbol map $\sigma_p$ of \eqref{eqn:top-symbol} induces a $G$-equivariant injection
	\begin{equation*}
		\gr_{\Gamma}^p S_\mu
		\hookrightarrow
		\mathrm{H}^0 \left( G/B, \;\mathcal{F}_\mu \underset{\OO_{G/B}}{\otimes} \cL_{G/B}(\Sym^p N^*) \right).
	\end{equation*}
	If for all $k \geq 0$ we have
	\begin{equation}\label{eqn:brylinski-vanishing}
		\mathrm{H}^1 \left( G/B, \;\mathcal{F}_\mu \underset{\OO_{G/B}}{\otimes} \cL_{G/B}(\Sym^k N^*) \right) = 0,
	\end{equation}
	then the injection above is an isomorphism for every $p \geq 0$.
\end{lemma}
\begin{proof}
	The kernel of $\sigma_p$ is $\Gamma^{\le p-1} S_\mu$, whence the $G$-equivariant injection. Apply \cite[Theorem 4.4 and Corollary 4.6]{Bry89} to the affine bundle $\pi_{\mathrm{s}}$ with translation-vector bundle $Z_{\mathrm s}$ and the line bundle $\pi_{\mathrm{s}}^* \mathcal F_\mu$. The vanishing hypothesis in \textit{loc.\ cit.} is precisely \eqref{eqn:brylinski-vanishing}, under which the injection is an isomorphism.
\end{proof}

\begin{proposition}\label{prop:symbol}
	Assume $\mu \in \XpH$ satisfies \eqref{eqn:mu-vanishing}. For every $p \geq 0$, there is a $G$-equivariant isomorphism
	\begin{equation}\label{eqn:symbol}
		\gr_D^p S_\mu \simeq \mathrm{H}^0 \left( Z_{\mathrm s}, \cL_{Z_{\mathrm s}}(\CC_{-\mu}) \right)_p.
	\end{equation}
\end{proposition}
\begin{proof}
	We verify the vanishing hypothesis \eqref{eqn:brylinski-vanishing} first. By \cite[Theorem 4.10, (iv)\,$\Rightarrow$\,(i)]{Pan10} and \eqref{eqn:translation-bundle}, the assumption on $\mu$ gives
	\[ \mathrm{H}^i \left( Z_{\mathrm s}, \cL_{Z_{\mathrm s}}(\CC_{-\mu}) \right) = 0 \quad (i \geq 1). \]
	Since $\pi_Z$ is affine, \eqref{eqn:pbw} gives
	\[ \mathrm{H}^i \left(G/B, \;\mathcal{F}_\mu \underset{\OO_{G/B}}{\otimes} \cL_{G/B}(\Sym^k N^*) \right) \simeq \mathrm{H}^i \left( Z_{\mathrm s}, \cL_{Z_{\mathrm s}}(\CC_{-\mu}) \right)_k = 0 \quad (i \geq 1,\ k \geq 0). \]
	Thus \eqref{eqn:brylinski-vanishing} holds.
	
	Hence the injection in Lemma~\ref{lem:symbol-criterion} is actually a $G$-equivariant isomorphism. By Lemma~\ref{lem:filtrations}, its left-hand side is $\gr_D^p S_\mu$; by \eqref{eqn:pbw}, its right-hand side is $\mathrm{H}^0(Z_{\mathrm{s}}, \cL_{Z_{\mathrm{s}}}(\CC_{-\mu}))_p$.
\end{proof}

\begin{lemma}\label{lem:coho-grad}
	For every $\lambda \in \Xp$ and $\mu \in \XpH$ satisfying \eqref{eqn:mu-vanishing}, we have
	\begin{equation}\label{eqn:coho-grad}
		\sum_{p \geq 0} \dim \Hom_G \left( V_\lambda^*, \mathrm{H}^0 \left( Z_{\mathrm s}, \cL_{Z_{\mathrm s}}(\CC_{-\mu}) \right)_p \right) q^p = \mq_\lambda^\mu(q).
	\end{equation}
\end{lemma}
\begin{proof}
	As seen in the previous proof, $\mathrm{H}^i(Z_{\mathrm s}, \cL_{Z_{\mathrm s}}(\CC_{-\mu})) = 0$ for all $i \geq 1$. Thus only $i=0$ contributes to the formula in \cite[Theorem 3.8]{Pan10} with $\Psi = \Ds^+$. Comparing coefficients and using \cite[Remark 3.11]{Pan10} gives \eqref{eqn:coho-grad}.
\end{proof}

\begin{theorem}\label{thm:main}
	Let $G$ be of type $\mathrm{B}_n$ or $\mathrm{C}_n$ with $n \geq 2$, $\mathrm{F}_4$, or $\mathrm{G}_2$. For every $\lambda \in \Xp$ and every $\mu \in \XpH$ satisfying \eqref{eqn:mu-vanishing}, we have
	\[ \rbar_\lambda^\mu(q) = \mq_\lambda^\mu(q). \]
\end{theorem}
\begin{proof}
	For every $p \geq 0$, the space $D^{\leq p} S_\mu = \Gamma^{\leq p} S_\mu$ is finite-dimensional by Proposition \ref{prop:symbol}. Proposition~\ref{prop:evaluation} and exactness of $\Hom_G(V_\lambda^*,-)$ on finite-dimensional $G$-modules give
	\[ \dim \Hom_G(V_\lambda^*, \gr_D^p S_\mu) = \dim \frac{J_{\es}^p (M_\lambda^\mu)}{J_{\es}^{p-1}(M_\lambda^\mu)}. \]
	Summing over $p \geq 0$ and applying the $G$-equivariant isomorphism of Proposition~\ref{prop:symbol} followed by Lemma~\ref{lem:coho-grad}, we obtain
	\[ \sum_{p \geq 0} \dim \frac{J_{\es}^p(M_\lambda^\mu)}{J_{\es}^{p-1}(M_\lambda^\mu)} q^p = \mq_\lambda^\mu(q). \]
	The left-hand side equals $\rbar_\lambda^\mu(q)$ upon recalling Definition \ref{def:jump-polynomial}.
\end{proof}

This proves Theorem \ref{thm:main-intro} as well.

\section{Consequences}\label{sec:consequences}
In this section we record several simple consequences of Theorem~\ref{thm:main}. Denote by $\delta_{\lambda, \mu}$ Kronecker's $\delta$ symbol, where $\lambda, \mu \in \X$.

\begin{corollary}\label{cor:constant}
	For every $\lambda \in \Xp$ and every $\mu \in \XpH$ satisfying \eqref{eqn:mu-vanishing}, we have
	\[ \rbar_\lambda^\mu(0) = \mq_\lambda^\mu(0) = \delta_{\lambda, \mu}. \] 
\end{corollary}
\begin{proof}
	At $q = 0$, we have $\mathcal P_{\Ds^+,0}(\nu) = \delta_{\nu,0}$ for every $\nu \in \X$, Definition \ref{def:short-q} thus gives
	\[ \mq_\lambda^\mu(0) = \sum_{\substack{w \in \W \\ w(\lambda+\rho) = \mu+\rho}} (-1)^{\ell(w)}. \]
	The weight $\mu+\rho$ is $B$-dominant: $(\mu,\alpha^\vee) \geq 0$ for $\alpha \in \Dl^+$ by $H$-dominance, and for $\alpha \in \Ds^+$ we have $(\mu+\rho,\alpha^\vee) \geq -1 + (\rho,\alpha^\vee) \geq 0$. If $w \neq 1$, there exists $\alpha \in \Pi$ with $w^{-1}\alpha < 0$, so
	\[ (w(\lambda+\rho),\alpha^\vee) = (\lambda+\rho,w^{-1}\alpha^\vee) < 0. \]
	Thus only $w=1$ contributes to the sum, and only when $\mu = \lambda$. Hence $\mq_\lambda^\mu(0) = \delta_{\lambda,\mu}$, and Theorem~\ref{thm:main} gives the same result for $\rbar_\lambda^\mu(0)$.
\end{proof}

\begin{corollary}\label{cor:wall}
	Let $\lambda \in \Xp$, let $\mu \in \XpH$ satisfying \eqref{eqn:mu-vanishing}, and let $\alpha \in \Pi_{\mathrm{s}}$ satisfy $(\mu, \alpha^\vee) = -1$. Denote the reflection associated with $\alpha$ by $s_\alpha \in \W$. Then $\mu + \alpha = s_\alpha \mu$ satisfies \eqref{eqn:mu-vanishing} and
	\[ \rbar_\lambda^\mu(q) = q \rbar_\lambda^{\mu+\alpha}(q). \]
\end{corollary}
\begin{proof}
	We derive the wall identity for the short $q$-analogue and then apply Theorem~\ref{thm:main}. Since $(\mu,\alpha^\vee) = -1$, we have $\mu+\alpha = s_\alpha\mu$ and $s_\alpha(\mu+\rho) = \mu+\rho$. For every $\nu \in \X$, split the partition function according to the number of occurrences of $\alpha$:
	\[ \mathcal P_{\Ds^+,q}(\nu) = \mathcal P_{\Ds^+\smallsetminus\{\alpha\},q}(\nu) + q\,\mathcal P_{\Ds^+,q}(\nu-\alpha). \]
	In view of Definition \ref{def:short-q}, this gives
	\begin{align*}
		\mq_\lambda^\mu(q) & = \sum_{w \in \W} (-1)^{\ell(w)} \mathcal P_{\Ds^+\smallsetminus\{\alpha\},q} \left( w(\lambda+\rho)-(\mu+\rho) \right) \\
		& \quad + q \mq_\lambda^{\mu+\alpha}(q).
	\end{align*}
	The first sum vanishes: $s_\alpha$ permutes $\Ds^+\smallsetminus\{\alpha\}$ and fixes $\mu+\rho$, so the summands for $w$ and $s_\alpha w$ have opposite signs. Hence $\mq_\lambda^\mu(q) = q \mq_\lambda^{\mu + \alpha}(q)$.

	Before applying Theorem~\ref{thm:main} at $\mu+\alpha$, we verify that $\mu+\alpha = s_\alpha\mu$ satisfies \eqref{eqn:mu-vanishing}. For $\beta \in \Dl^+$, we have $s_\alpha\beta \in \Dl^+$ since $s_\alpha$ permutes $\Dl^+$, and hence
	\[ (s_\alpha\mu,\beta^\vee) = (\mu,(s_\alpha\beta)^\vee) \geq 0 \]
	by $H$-dominance of $\mu$. For $\beta \in \Ds^+\smallsetminus\{\alpha\}$, we have $s_\alpha\beta \in \Ds^+\smallsetminus\{\alpha\}$, so the assumption \eqref{eqn:mu-vanishing} on $\mu$ gives
	\[ (s_\alpha\mu,\beta^\vee) = (\mu,(s_\alpha\beta)^\vee) \geq -1. \]
	Finally,
	\[ (s_\alpha\mu,\alpha^\vee) = -(\mu,\alpha^\vee) = 1 \geq -1. \]
	Thus $s_\alpha\mu \in \XpH$ and $s_\alpha\mu$ satisfies \eqref{eqn:mu-vanishing}.

	Now Theorem~\ref{thm:main} at $\mu$ and $\mu+\alpha = s_\alpha\mu$ gives
	\[ \rbar_\lambda^\mu(q) = \mq_\lambda^\mu(q), \quad \rbar_\lambda^{\mu+\alpha}(q) = \mq_\lambda^{\mu+\alpha}(q). \]
	Substitution into $\mq_\lambda^\mu(q) = q \mq_\lambda^{\mu+\alpha}(q)$ yields the asserted recurrence $\rbar_\lambda^\mu(q) = q \rbar_\lambda^{\mu+\alpha}(q)$.
\end{proof}

\begin{remark}\label{rem:short-wall}
	The polynomial identity $\mq_\lambda^\mu(q) = q\,\mq_\lambda^{\mu+\alpha}(q)$ in the proof of Corollary~\ref{cor:wall} holds for every $\lambda \in \Xp$ and $\mu \in \X$ with $(\mu,\alpha^\vee) = -1$; the assumption \eqref{eqn:mu-vanishing} is needed only to apply Theorem~\ref{thm:main}.
\end{remark}

For $\mu \in \XpH$, let $\mu^+$ be the unique element of $\Ws\mu$ satisfying $(\mu^+,\alpha^\vee) \geq 0$ for all $\alpha \in \Pi_{\mathrm{s}}$. By \cite[Lemma 4.7]{Pan10}, the $B$-dominant element in $\W\mu$ lies in $\Ws\mu$, hence equals $\mu^+$. Thus $\mu^+ \in \Xp$; in particular, $\mu^+ \in \XpH$. By the same lemma,
\[ \mu^+ - \mu \in \sum_{\beta \in \Pi_{\mathrm s}} \Z_{\geq0} \beta. \]

\begin{corollary}\label{cor:gallery}
	For every $\lambda \in \Xp$ and every $\mu \in \XpH$ satisfying \eqref{eqn:mu-vanishing}, put $d = \hgt(\mu^+ - \mu)$. Then
	\[ \rbar_\lambda^\mu(q) = q^d \rbar_\lambda^{\mu^+}(q). \]
	In particular, the coefficient of $q^d$ in $\rbar_\lambda^\mu(q)$ is $\delta_{\lambda, \mu^+}$.
\end{corollary}
\begin{proof}
	First, we construct a sequence $\mu_0, \ldots, \mu_d \in \XpH$ satisfying \eqref{eqn:mu-vanishing} with $\mu_0 = \mu$ and $\mu_d = \mu^+$, each step adding a short simple root. Suppose $\mu_0, \ldots, \mu_j$ have been constructed, $\mu_j \neq \mu^+$, and
	\[ \mu^+ - \mu_j = \sum_{\beta \in \Pi_{\mathrm{s}}} c_\beta \beta \quad (c_\beta \in \Z_{\geq 0}). \]
	Since $\mu^+$ is the unique element of $\Ws\mu_j$ with nonnegative pairings with all short simple coroots, there is $\alpha_j \in \Pi_{\mathrm s}$ with $(\mu_j,\alpha_j^\vee) < 0$; the assumption \eqref{eqn:mu-vanishing} on $\mu_j$ gives $(\mu_j, \alpha_j^\vee) = -1$. Put
	\[ \mu_{j+1} \coloneqq s_{\alpha_j} \mu_j = \mu_j+\alpha_j. \]
	Since $(\mu^+, \alpha_j^\vee) \geq 0$ and $(\beta,\alpha_j^\vee) \leq 0$ for $\beta \in \Pi_{\mathrm s}\smallsetminus\{\alpha_j\}$, we obtain
	\[ 1 \leq (\mu^+ - \mu_j, \alpha_j^\vee) \leq 2c_{\alpha_j}. \]
	Thus $c_{\alpha_j} \geq 1$. Subtracting $\alpha_j$ still yields a nonnegative combination and decreases its height by $1$, so $\hgt(\mu^+ - \mu_{j+1}) = \hgt(\mu^+-\mu_j)-1$. By $(\mu_j, \alpha_j^\vee) = -1$ and Corollary~\ref{cor:wall}, we infer that $\mu_{j+1}$ satisfies \eqref{eqn:mu-vanishing}. Hence the construction reaches $\mu_d = \mu^+$ after exactly $d$ steps.
	
	An iteration of Corollary~\ref{cor:wall} then gives
	\[ \rbar_\lambda^\mu(q) = q^d \rbar_\lambda^{\mu^+}(q). \]
	The coefficient formula follows from Corollary~\ref{cor:constant} applied at $\mu^+$.
\end{proof}

\begin{remark}
	For $\mu$ satisfying \eqref{eqn:mu-vanishing} and $d = \hgt(\mu^+ - \mu)$, the proof of \cite[Proposition 4.11]{Pan10} gives $\ell(w) = d$ for the minimal Weyl-group element $w$ sending $\mu$ to $\mu^+$.
\end{remark}

\printbibliography[heading=bibintoc]

\vspace{1em}
\begin{flushleft} \small
	W.-W. Li: Beijing International Center for Mathematical Research / School of Mathematical Sciences, Peking University. No.\ 5 Yiheyuan Road, 100871 Beijing, People's Republic of China. \\
	E-mail address: \href{mailto:wwli@bicmr.pku.edu.cn}{\texttt{wwli@bicmr.pku.edu.cn}}
\end{flushleft}

\end{document}